\documentclass[a4paper,12pt]{article}

\usepackage[T1]{fontenc}
\usepackage{lmodern}
\usepackage{amsmath,amsfonts,amssymb,amsthm}
\usepackage{indentfirst}
\usepackage{authblk}
\usepackage{microtype}
\usepackage{needspace}
\usepackage[numbers,square,sort&compress]{natbib}
\usepackage{hyperref}
\hypersetup{hidelinks,
  pdftitle={A regularity criterion on moving annuli for the axisymmetric Navier\textendash Stokes equations},
  pdfauthor={Yiping Zhang}}

\allowdisplaybreaks[2]
\numberwithin{equation}{section}

\newtheorem{theorem}{Theorem}[section]
\newtheorem{lemma}[theorem]{Lemma}
\newtheorem{prop}[theorem]{Proposition}
\newtheorem{cor}[theorem]{Corollary}
\theoremstyle{definition}
\newtheorem{example}[theorem]{Example}
\theoremstyle{remark}
\newtheorem{rmk}[theorem]{Remark}

\newcommand{\R}{\mathbb{R}}
\newcommand{\eps}{\varepsilon}
\newcommand{\Om}{\Omega}
\newcommand{\grad}{\nabla}
\newcommand{\diver}{\operatorname{div}}
\newcommand{\dd}{\,\mathrm{d}}
\newcommand{\Gmax}{M_{\Gamma}}
\newcommand{\Qt}{\widetilde Q}
\newcommand{\Tmax}{T_*}
\newcommand{\cP}{c_{\mathrm{P}}}
\newcommand{\cR}{c_{\mathrm{R}}}
\newcommand{\Arem}{A_{\mathrm{R}}}
\newcommand{\Brem}{B_{\mathrm{R}}}
\newcommand{\Pcore}{P_{\mathrm{core}}}
\newcommand{\Qcore}{Q_{\mathrm{core}}}
\newcommand{\Pann}{P_{\mathrm{ann}}}
\newcommand{\Qann}{Q_{\mathrm{ann}}}
\newcommand{\Iout}{I_{\mathrm{out}}}
\newcommand{\ind}{\mathbf{1}}
\newcommand{\blfootnote}[1]{%
  \begingroup
  \renewcommand{\thefootnote}{}\footnote{#1}%
  \addtocounter{footnote}{-1}%
  \endgroup}

\begin{document}

\title{A regularity criterion on moving annuli\\
for the axisymmetric Navier--Stokes equations}
\author[a,b]{Yiping Zhang\thanks{Email: \href{mailto:zhangyiping161@mails.ucas.ac.cn}{zhangyiping161@mails.ucas.ac.cn}}}
\affil[a]{\footnotesize School of Mathematics and Statistics, and Hubei Key Laboratory of
Mathematical Sciences, Central China Normal University, Wuhan 430079, China}
\affil[b]{\footnotesize Key Laboratory of Nonlinear Analysis \& Applications
(Ministry of Education), Central China Normal University, Wuhan 430079, China}
\date{}
\maketitle

\begin{abstract}
We establish a regularity criterion on moving annuli for the
three-dimensional axisymmetric Navier--Stokes equations with swirl.
For $H^2$ initial velocity and bounded initial circulation,
we prove global regularity if $\Gamma=ru^\theta$ satisfies
$$
 S^{3/2}
 \sup_{\substack{0<t<\Tmax,\,z\in\R\\0<R\le e^{-a}}}
 \int_{e^{-S}R}^{R}|\Gamma(t,r,z)|^2\,\frac{\mathrm{d}r}{r}
 \le\eta_*,
$$
for some $a>0$ and a single $S$ above an explicit threshold
depending on $a$ and the initial data. Here $\Tmax$ denotes the
maximal existence time and $\eta_*>0$ is an absolute constant.
Our criterion allows the radial $L^2(\mathrm{d}r/r)$ mass of the
circulation to concentrate on a few dyadic annuli within each
moving annulus and does not appear to follow directly from the
quarter-logarithmic pointwise criterion of Li, Liu and
Zhang~\cite{LiLiuZhang2026}.
Given any bounded nonnegative measurable function $h$, we construct
profiles with radial envelope $h$. For these profiles, the normalized
annular integral tends to zero as $a=S\to\infty$.
In particular, these profiles may have a uniformly positive
supremum over time and height at every sufficiently small radius.
Our criterion also recovers the dependence on the initial data
in Chang's dyadic criterion~\cite{Chang2026} for the unforced equations.
\end{abstract}

\section{Introduction}\label{sec:intro}

\subsection{Circulation near the symmetry axis}

We consider the Cauchy problem for the incompressible Navier--Stokes
equations with unit viscosity in $\R^3$,
\begin{equation}\label{eq:NS}
 \partial_t u+u\cdot\grad u-\Delta u+\grad p=0,\qquad
 \diver u=0,\qquad u|_{t=0}=u_0.
\end{equation}
Here $u$ is the velocity and $p$ is the pressure. In cylindrical
coordinates $(r,\theta,z)$, an axisymmetric velocity has the form
$$
 u=u^r(t,r,z)e_r+u^\theta(t,r,z)e_\theta+u^z(t,r,z)e_z,
$$
where $e_r=(\cos\theta,\sin\theta,0)$,
$e_\theta=(-\sin\theta,\cos\theta,0)$ and $e_z=(0,0,1)$.
Throughout the paper, we assume that $u_0\in H^2(\R^3)$ is
axisymmetric and divergence-free and that its initial circulation
$\Gamma_0=ru_0^\theta$ belongs to $L^\infty(\R^3)$. We denote by
$u\in C([0,\Tmax);H^2(\R^3))$ the maximal strong solution of
\eqref{eq:NS}.

Global regularity in the absence of swirl is classical
\cite{Ladyzhenskaya1968,UkhovskiiIudovich1968,LeonardiEtAl1999}.
For flows with swirl, Hou, Lei and Li \cite{HouLeiLi2008} proved
global regularity for a class of large anisotropic initial data in
the axially periodic setting. They assumed that the initial stream
function $\psi^\theta$, swirl velocity $u^\theta$ and azimuthal
vorticity $\omega^\theta$ are odd in $z$. Liu
\cite{Liu2022} treated data in critical spaces with a sufficiently
small initial swirl component. For general data the circulation
$\Gamma=ru^\theta$ satisfies
\begin{equation}\label{eq:Gamma}
 \partial_t\Gamma+u^r\partial_r\Gamma+u^z\partial_z\Gamma
   =\left(\partial_r^2-\frac1r\partial_r+\partial_z^2\right)\Gamma .
\end{equation}
Then the maximum principle~\cite{ChaeLee2002,LeiZhang2017} gives
\begin{equation}\label{eq:maximum}
 |\Gamma(t,r,z)|\le\Gmax,\qquad \Gmax:=\|\Gamma_0\|_{L^\infty}.
\end{equation}
Under the Navier--Stokes scaling
$u_\sigma(t,X)=\sigma u(\sigma^2t,\sigma X)$, $\sigma>0$, the
circulation becomes $\Gamma(\sigma^2t,\sigma r,\sigma z)$.
Thus \eqref{eq:maximum} is scale invariant. A central question for
flows with swirl is how much additional control of $\Gamma$ near
$r=0$ suffices to exclude a finite singular time.

Chen, Fang and Zhang \cite{ChenFangZhang2017} obtained regularity
criteria in terms of the swirl by estimating the pair of rescaled
vorticities $\omega^r/r$ and $\omega^\theta/r$. One line of work
asks for a bound of the form
\begin{equation}\label{eq:logfamily}
 |\Gamma(t,r,z)|\le C\bigl(\log(1/r)\bigr)^{-k}
 \quad\text{for all sufficiently small }r,
\end{equation}
uniformly in $t$ and $z$. Zhang \cite{Zhang2015} treated $k>2$,
and the form boundedness condition of Lei and Zhang
\cite{LeiZhang2017} covers $k=2$. Wei \cite[Corollary~1.1]{Wei2016}
established \eqref{eq:logfamily} as a sufficient condition with
$k=3/2$ and $C=1$ by using a truncated Hardy inequality and a
weighted energy of the two rescaled vorticities. For a survey of related results
we refer to Zhang and Pan \cite{ZhangPan2022}. More recently,
Palasek \cite[Theorem~1.1]{Palasek2026} proved \eqref{eq:logfamily}
sufficient with $k=5/4$ and a suitable absolute coefficient $c_*>0$.
The gain comes from a trace estimate for one of the terms in
the equation for $\omega^r/r$.
Zhou \cite{Zhou2026} also studied the exponent $5/4$ by means
of a Hardy estimate for $\grad(u^r/r)$.

In a recent preprint, Li, Liu and Zhang
\cite[Theorem~1.1]{LiLiuZhang2026} obtain regularity under
\eqref{eq:logfamily} for every $k>1/4$ with an arbitrary finite
coefficient, and for $k=1/4$ with a sufficiently small absolute
coefficient. They require the bound only for $t_0\le t<\Tmax$
with some $0<t_0<\Tmax$. Their two proofs use, respectively,
one-dimensional variational problems and a convex functional of
axial wavelet coefficients. Our hypothesis measures
the radial integral of $|\Gamma|^2$ at fixed time and height. Moreover,
Proposition~\ref{prop:prescribed} provides bounded measurable profiles
for which the annular integral is uniformly small in $z$, even though
their radial envelopes remain bounded away from zero as $r\to0$.

Two approaches to radial averaging have been developed in this setting.
Palasek \cite[Remark~1.4]{Palasek2026} considered the distribution
of the radial envelope $\sup_{t,z}|\Gamma(t,r,z)|$ on intervals
$[x,2x]$ in the logarithmic coordinate $s=\log(1/r)$. Chang
\cite[Theorem~1 and Corollary~3]{Chang2026}, on the other hand,
proved a maximal trace estimate and used it to control the stretching
term by a radial integral at fixed time and height. His hypothesis measures
the circulation on each dyadic annulus $[r/2,r]$. In particular,
large values of $|\Gamma|$ at different heights need not occur at
the same radii.

In this paper, we ask how much circulation can be concentrated on a few of these
annuli. We fix a base radius $e^{-a}$ and a logarithmic width $S$.
At each time and height, we integrate $|\Gamma|^2$ with respect to
$\mathrm{d}r/r$ over $[e^{-S}R,R]$ for every $0<R\le e^{-a}$.
In logarithmic coordinates, these intervals are $[x,x+S]$ with
$x\ge a$. A single dyadic annulus can carry a substantial fraction
of the mass allowed on the entire interval.

Before stating our main results, we introduce some related regularity criteria.
The drift in \eqref{eq:Gamma} consists of the meridional components
$u^r$ and $u^z$. Bounds on these components change the decay one
needs to assume for the circulation. For instance, Li and Pan
\cite[Theorem~1.1]{LiPan2019} considered the simultaneous bounds
$$
 r\bigl(|u^r|+|u^z|\bigr)\le C(1+|\log r|)^\beta,\qquad
 |\Gamma|\le C(1+|\log r|)^{-\alpha},
$$
where $0<\alpha\le1$ and $0\le\beta<\alpha/6$.
Here $\alpha$ can be arbitrarily small and positive.
Theorem~\ref{thm:main} below places its additional hypothesis entirely
on $\Gamma$. The distribution of $|\Gamma|$ among the radii enters
the estimates for both rescaled vorticities.

Several related criteria control the velocity up to a possible
singular time $T$. Chen and coauthors
\cite{ChenStrainYauTsai2008,ChenStrainTsaiYau2009} treated, in
particular, the bounds $|u|\le C(r^2+T-t)^{-1/2}$ and
$|u|\le C(T-t)^{-1/2}$. Koch, Nadirashvili, Seregin
and {\v S}ver{\'a}k \cite{KochEtAl2009} used Liouville theorems for
ancient solutions to rule out blow-up under the spatial bound
$|u|\le C/r$. For initial data
$u_0\in L^2(\R^3)\cap L^\infty(\R^3)\cap C^3(\R^3)$ with bounded
initial circulation, Zhang \cite[Theorem~1.1]{Zhang2026} obtained
a one-sided regularity criterion involving only the radial velocity,
$u^r\ge-C(T-t)^{-1/2}$.

Pan \cite{Pan2016} and Seregin \cite{Seregin2022} developed slightly
supercritical regularity criteria in the axisymmetric setting.
For local solutions, Chen, Tsai and Zhang \cite{ChenTsaiZhang2022}
derived a decay estimate for the circulation of the form
$C\exp(-c|\log r|^\tau)$, $0<\tau<1$, under a slightly supercritical
condition. Lei and Ren \cite[Theorem~C]{LeiRen2024} proved a local
small-swirl criterion in which the threshold for the circulation
depends on local energy quantities. O{\.z}a{\'n}ski and Palasek
\cite{OzanskiPalasek2023} obtained quantitative bounds for the
velocity and its derivatives in terms of the weak $L^3$ norm
of the velocity. In our setting, the threshold $\eta_*$ is absolute.
The initial norms determine which pairs of base radius and
logarithmic width are admissible.

\subsection{Main result}\label{sec:main}

For $0<r<1$, we introduce the logarithmic coordinate and the
absolute value of the circulation
$$
 s=\log(1/r),\qquad G(t,s,z)=|\Gamma(t,e^{-s},z)|.
$$
For $a,S>0$, we define
\begin{equation}\label{eq:windows}
 \mathcal Q(a,S)=
 \sup_{\substack{0<t<\Tmax,\\ z\in\R,\  x\ge a}}
       \int_x^{x+S}G(t,s,z)^2\dd s,
 \qquad \Qt(S)=\mathcal Q(S,S).
\end{equation}
The parameter $a$ determines the outermost radius $e^{-a}$ and
$S$ is the length of each interval in logarithmic coordinates.
By \eqref{eq:maximum}, $\mathcal Q(a,S)\le S\Gmax^2$.

To state the dependence on the initial data, let
$\omega_0=\nabla\times u_0$, $J_0=\omega_0^r/r$ and
$\Om_0=\omega_0^\theta/r$. With $\|\cdot\|_2$ denoting the
$L^2(\R^3)$ norm, set
\begin{equation}\label{eq:M1}
 M_1=(1+\Gmax)\|u_0\|_2,\qquad
 M_0=(\|J_0\|_2+\|\Om_0\|_2)M_1^3,\qquad
 X(a)=\max\{M_0^{1/4},e^{a/2}M_1\}.
\end{equation}
We write $\log^+ y=\log\max\{1,y\}$ for $y\ge0$.

\begin{theorem}\label{thm:main}
Let $u_0\in H^2(\R^3)$ be axisymmetric and divergence-free with
$\Gamma_0\in L^\infty(\R^3)$, and let $u$ be the maximal strong
solution of \eqref{eq:NS}. There exist absolute constants
$S_0\ge1$ and $\eta_*>0$ such that either of the following
conditions implies $\Tmax=\infty$.
\begin{subequations}
\par\smallskip\noindent
\textup{(i) Two-parameter criterion.}
For some $a>0$ and $S\ge S_0$,
\begin{equation}\label{eq:finite}
 X(a)\le e^{3S/4},\qquad S^{3/2}\mathcal Q(a,S)\le\eta_* .
\end{equation}
\noindent
\textup{(ii) Single-scale criterion.}
For some $S\ge S_*(u_0)$,
\begin{equation}\label{eq:main}
 S^{3/2}\Qt(S)\le\eta_*,\qquad
 S_*(u_0):=\max\left\{S_0,\tfrac13\log^+ M_0,4\log^+ M_1\right\}.
\end{equation}
\end{subequations}
With the common choice of constants in Section~\ref{sec:proof},
one may take $\eta_*=c_*^2$, where $c_*$ is an admissible
coefficient in \cite[Theorem~1.1]{Palasek2026}.
\end{theorem}

To see the geometry of part~\textup{(ii)}, set $r_0=e^{-S}$,
$R=e^{-x}$ and $r=e^{-s}$. The condition in \eqref{eq:main} is
equivalent to the existence of some $0<r_0\le e^{-S_*(u_0)}$ such that
\begin{equation}\label{eq:radial}
 \left(\log\frac1{r_0}\right)^{3/2}
 \sup_{\substack{0<t<\Tmax,\ z\in\R\\0<R\le r_0}}
 \int_{r_0R}^{R}|\Gamma(t,r,z)|^2\,\frac{\mathrm{d}r}{r}
 \le\eta_* .
\end{equation}
Fixing $r_0$ fixes the ratio of the two radii. The supremum still
tests every outer radius $R$ down to the axis. In part~\textup{(i)},
the ratio is $e^{-S}$ and the upper bound on $R$ is $e^{-a}$.
Neither condition requires a separate pointwise decay estimate for
$\Gamma$.

\subsection{Comparison with radial and dyadic conditions}\label{sec:compare}
We compare the hypotheses of Theorem~\ref{thm:main} with the pointwise
and integral conditions in \cite{Palasek2026,Chang2026,LiLiuZhang2026,Shahmurov2026}.

To distinguish between taking the supremum over time and height
before and after radial integration, we set
\begin{equation}\label{eq:envelope}
 w(s)=\sup_{t,z}G(t,s,z),\qquad
 Q(S)=\sup_{x\ge S}\int_x^{x+S}w(s)^2\dd s.
\end{equation}
Here and below $t$ and $z$ range over $(0,\Tmax)$ and $\R$,
respectively, unless specified otherwise. Since $\Qt(S)\le Q(S)$,
the bound
\begin{equation}\label{eq:envelope-tests}
 S^{3/2}Q(S)\le\eta_*
\end{equation}
at one $S\ge S_*(u_0)$ implies \eqref{eq:main}. Taking the supremum
in $(t,z)$ after integration, as in \eqref{eq:main}, can give a
strictly smaller quantity.

\noindent\textbf{Pointwise criteria.}
For $0<t_0<\Tmax$, write
$$
 w_{t_0}(s)=\sup_{t_0\le t<\Tmax,\,z\in\R}G(t,s,z),
 \qquad W_{t_0}(N)=\sup_{s\ge N}w_{t_0}(s).
$$
Li, Liu and Zhang~\cite[Theorem~1.1]{LiLiuZhang2026} prove global
regularity if $w_{t_0}(s)\le A s^{-k}$ for all sufficiently large
$s$, with arbitrary finite $A$ when $k>1/4$ and sufficiently small
$A$ when $k=1/4$. Example~\ref{ex:llz} gives bounded profiles that
satisfy \eqref{eq:main} but violate this pointwise condition.

For smooth, rapidly decreasing initial data, Shahmurov
\cite[Theorem~1.1]{Shahmurov2026} rules out a finite maximal
existence time $\Tmax$ under the lateral surface condition
$$
 \liminf_{s\to\infty}
    \left(\frac{s}{\log s}\right)^{3/4}w_{t_0}(s)<c_{\rm S}
$$
for an absolute $c_{\rm S}>0$.

\noindent\textbf{Radial averages of the envelope.}
If $w(s)\le c_*s^{-5/4}$ for $s\ge a_0>0$, as in
\cite[Theorem~1.1]{Palasek2026}, then every
$S\ge\max\{a_0,S_*(u_0)\}$ satisfies
$$
 S^{3/2}Q(S)\le c_*^2 S^{3/2}\int_S^{2S}s^{-5/2}\dd s
 =\tfrac23(1-2^{-3/2})c_*^2<\eta_*.
$$
Palasek \cite[Remark~1.4]{Palasek2026} also considered the bounds
\begin{equation}\label{eq:remark}
 \begin{aligned}
 \Arem&=\limsup_{s\to\infty}s^{3/4}w(s)<\infty,\\
 \Brem&=\limsup_{x\to\infty}x^{3/2}
                    \int_x^{2x}w(s)^2\dd s
             \le\cR\min\{1,\Arem^{-2}\},
 \end{aligned}
\end{equation}
with $\cR$ sufficiently small and the minimum interpreted as $1$
when $\Arem=0$. The inclusion $[x,x+S]\subseteq[x,2x]$ for $x\ge S$
gives $\limsup_{S\to\infty} S^{3/2}\Qt(S)\le\Brem$.
Thus $\Brem<\eta_*$ suffices for \eqref{eq:main}.

For solutions of \eqref{eq:NS}, the criterion of Li, Liu and Zhang
gives regularity under the sole assumption $\Brem<\infty$. Indeed, fix
$0<t_0<\Tmax$. For every sufficiently large $x$, averaging over
$[x,2x]$ gives some $s_x\in[x,2x]$ such that
$$
 w(s_x)^2\le\frac1x\int_x^{2x}w(s)^2\dd s
              \le (1+\Brem)x^{-5/2}.
$$
Set $R_x=e^{-s_x}$. On the lateral boundary $r=R_x$ we have
$|\Gamma|\le w(s_x)$, while at time $t_0$ we have
$|\Gamma|\le R_x\|u(t_0)\|_\infty$ for $r\le R_x$.
On each compact time interval $[t_0,T]\subset(0,\Tmax)$, continuity
in $H^2(\R^3)$ implies that $u$ is uniformly bounded and tends to
zero uniformly as $|z|\to\infty$. We may therefore apply the maximum
principle for \eqref{eq:Gamma} to both signs of $\Gamma$ on
$\delta<r<R_x$, $|z|<L$, and let $\delta\downarrow0$ and $L\to\infty$.
Since $\Gamma$ vanishes on the axis and $e^{-2x}\le R_x\le e^{-x}$,
letting $T\uparrow\Tmax$ gives
$$
 W_{t_0}(2x)
 \le \max\{w(s_x),R_x\|u(t_0)\|_\infty\}
 \le (1+\Brem)^{1/2}x^{-5/4}+e^{-x}\|u(t_0)\|_\infty .
$$
For the same comparison on a cylinder, see
\cite[Section~1.1]{Shahmurov2026}. Taking $x=N/2$ gives
$N^{1/4}W_{t_0}(N)\to0$ as $N\to\infty$. Hence $\Tmax=\infty$
by \cite[Theorem~1.1 and Remark~1.2]{LiLiuZhang2026}.
The averaging step selects a single radius valid for all $t$ and $z$.
In \eqref{eq:windows} the supremum is taken after integration, so
the radius obtained by averaging may depend on both $t$ and $z$.

\noindent\textbf{Dyadic annuli.}
To express Chang's condition, let $\ell=\log 2$ and set
\begin{equation}\label{eq:dyadnorm}
 D(a)=\sup_{t,z}\sup_{x\ge a}
       \left(\int_x^{x+\ell}G(t,s,z)^2\dd s\right)^{1/2}.
\end{equation}
Chang \cite[Corollary~3, (8)]{Chang2026} considers smooth
finite-energy solutions up to a finite time $T$, with Schwartz
initial data and a smooth, spatially Schwartz force. With the
time supremum in \eqref{eq:dyadnorm} taken over $(0,T)$, his
continuation condition is
\begin{equation}\label{eq:chang}
 D(a)\le c\,\bigl[\log(B_1+B_2 e^a)\bigr]^{-5/4}
 \qquad\text{for some }a>0.
\end{equation}
Here $e^{-a}$ is the base radius, $c$ is universal, and $B_1,B_2$
depend on the data, the force and $T$. We use the closed endpoint
$x=a$ by continuity. In the unforced setting we can compare the
hypotheses up to a prospective finite maximal time $T=\Tmax$.

It is important to distinguish \eqref{eq:chang} from the
sufficient condition in \cite[(9)]{Chang2026}, which bounds
each dyadic norm by a small multiple of
$(1+\log(r_{\rm d}/r))^{-5/4}$ for all $0<r<r_{\rm d}$, with
$r_{\rm d}>0$ fixed.
For $S\ge\ell$, covering an interval of length $S$ by intervals
of length $\ell$ gives
\begin{equation}\label{eq:cover}
 D(S)^2\le\Qt(S)\le
       \left\lceil S/\ell\right\rceil D(S)^2.
\end{equation}
Thus $D(S)\le c' S^{-5/4}$ at one $S\ge S_*(u_0)$ implies
\eqref{eq:main} for sufficiently small $c'$. Conversely,
\eqref{eq:cover} gives only $D(S)\le\sqrt{\eta_*}\,S^{-3/4}$
at the selected scale.

The profile in Section~\ref{sec:first} satisfies
\eqref{eq:envelope-tests} at selected scales even though
$S^{5/4}D_f(S)\to\infty$, where $D_f$ is its dyadic norm.
Example~\ref{ex:llz} shows that the exponent $3/4$ in the estimate
$D(S)\le\sqrt{\eta_*}\,S^{-3/4}$ following \eqref{eq:cover} is
sharp for bounded profiles. For any fixed $B_1\ge e$, $B_2>0$ and $c>0$
in \eqref{eq:chang}, Example~\ref{ex:llz} also gives a single profile
that satisfies \eqref{eq:main} for all sufficiently large $S$ but
violates the circulation bounds of Li--Liu--Zhang, Palasek,
Shahmurov and Chang simultaneously. In particular,
\eqref{eq:chang} fails for every $a>0$.

By choosing $a$ and $S$ separately in
Theorem~\ref{thm:main}\textup{(i)}, we recover the dependence on
the initial data in the unforced case of \eqref{eq:chang}, up to
absolute constants (Corollary~\ref{cor:chang}).
Section~\ref{sec:scope} compares the two criteria in Theorem~\ref{thm:main}
with the radial coordinate and the data parameters $M_0$ and $M_1$ held fixed.

\subsection{Outline of the proof}
Fix $a$ and $S$ as in \eqref{eq:finite}. The energy argument
selects a time-dependent outer radius $r_1(t)\le r_0=e^{-a}$ and
an inner radius $\rho(t)$ such that
$$
 e^{-S}r_1(t)\le\rho(t)\le r_1(t).
$$
Thus the annulus $[\rho(t),r_1(t)]$ lies in the interval tested
at $R=r_1(t)$, even if $r_1(t)$ approaches zero. We control the
core $(0,\rho(t))$ by the velocity and vorticity at time $t$.
By the Cauchy--Schwarz inequality, the contribution of the
annulus to the coefficient of the radial derivative term in
the truncated Hardy estimate is bounded by
$$
 \left(\int_0^S y^2\dd y\right)^{1/2}\mathcal Q(a,S)^{1/2}
 =\frac{S^{3/2}}{\sqrt3}\mathcal Q(a,S)^{1/2}.
$$
Chang's maximal trace estimate controls both derivatives of
$u^r/r$ in the stretching term. In the resulting estimate, the
annular contribution to the coefficient multiplying the product
of the derivative norms is bounded by $C\mathcal Q(a,S)^{1/2}$.
Multiplying these two coefficient bounds yields the factor
$$
 S^{3/2}\mathcal Q(a,S),
$$
which explains the normalization in \eqref{eq:finite}.

More precisely, Section~\ref{sec:energy} presents the energy criterion,
and Section~\ref{sec:annuli} establishes the truncated Hardy estimate
\eqref{eq:Hardy} and the stretching estimate \eqref{eq:stretch} required
by this criterion.
Section~\ref{sec:proof} proves Theorem~\ref{thm:main} first for
a fixed pair $(a,S)$ and then for $a=S$.
Section~\ref{sec:examples} gives a regularity criterion in terms of
exceptional sets and compares the hypotheses on bounded profiles.

\section{The energy criterion}\label{sec:energy}

\subsection{Preliminaries}\label{sec:preliminaries}

Unless specified otherwise, spatial norms are taken over
$(0,\infty)\times\R$ in $(r,z)$, with measure
$\mathrm{d}\mu=2\pi r\dd r\dd z$. For simplicity, we write
$$
 \|h\|_2^2=\int |h|^2\dd\mu,\qquad
 \|h\|_{2,D}^2=\int_D |h|^2\dd\mu,\qquad
 \|h(r,\cdot)\|_{L_z^2}^2=\int_\R |h(r,z)|^2\dd z.
$$
For instance, $\|h\|_{2,\{r\ge a\}}$ is the norm over $r\ge a$ and
all $z$. The measure $\mathrm{d}\mu$ includes the angular factor $2\pi$
in the squared three-dimensional norm. Derivatives of vector fields and
Hessians of scalars are Euclidean derivatives. For an axisymmetric
scalar $h$, $|\grad h|^2=|\partial_r h|^2+|\partial_z h|^2$. 
We will also use the following identity
\begin{equation}
|\nabla u|^2
= |\nabla u^r|^2 + |\nabla u^\theta|^2 + |\nabla u^z|^2
+ (u^r/r)^2 + (u^\theta/r)^2.
\end{equation}
In what follows, $C$ denotes an absolute constant that may vary between
occurrences.

The vorticity $\omega=\grad\times u$ has the following components.
$$
 \omega^r=-\partial_z u^\theta,\qquad
 \omega^\theta=\partial_z u^r-\partial_r u^z,\qquad
 \omega^z=\frac{1}{r}\partial_r(ru^\theta).
$$
Now, set
\begin{equation}\label{eq:rescaled}
 J=\frac{\omega^r}{r}=-\partial_z\left(\frac{u^\theta}{r}\right),
 \qquad \Om=\frac{\omega^\theta}{r},\qquad g=\frac{u^r}{r}.
\end{equation}
The quantities at $t=0$ carry a subscript $0$. The data norms in
Theorem~\ref{thm:main} are finite since axisymmetry gives
$$
 \|J_0\|_2^2+\|\Om_0\|_2^2
 =\|r^{-1}\partial_\theta\omega_0\|_2^2
 \le\|\grad\omega_0\|_2^2<\infty ,
$$
where $\partial_\theta$ acts on the full vorticity vector.

For every $0<t<\Tmax$, parabolic smoothing gives
$u(t)\in H^k(\R^3)$ for every integer $k\ge0$.
For each fixed $z\in\R$, the Cartesian components $\omega_1(t,x_1,0,z)$
and $\omega_2(t,x_1,0,z)$ are odd in $x_1$ by invariance under rotation
through $\pi$. Dividing by $x_1$ gives smooth even functions that agree
with $J$ and $\Om$, respectively, for $x_1=r>0$. Hence $J$ and
$\Om$ extend smoothly across the axis. Moreover, differentiating
$r^{-1}\partial_\theta\omega=J e_\theta-\Om e_r$ in $r$ and $z$
yields
$$
 |\grad J|^2+|\grad\Om|^2
 =\sum_{\xi\in\{e_r,e_z\}}|(\grad^2\omega)(\xi,e_\theta)|^2
 \le|\grad^2\omega|^2,
$$
since the frame is constant along these two directions. Thus
$J(t),\Om(t)\in H^1(\R^3)$. Their values on the axis are the
restrictions of $\partial_{x_1}\omega_1$ and $\partial_{x_1}\omega_2$,
respectively, and belong to $L_z^2$ by the Sobolev trace theorem
applied to these $H^2(\R^3)$ functions.

The case $u_0=0$ is immediate. For $u_0\ne0$, we use the scale
\begin{equation}\label{eq:lambda}
 \lambda(t)=\bigl(\|J(t)\|_2\,\|u^\theta(t)/r\|_2\bigr)^{1/2}.
\end{equation}
Now, let $\mathcal L=\partial_r^2+(3/r)\partial_r+\partial_z^2$ and
$D_t=\partial_t+u^r\partial_r+u^z\partial_z$ on axisymmetric scalars.
The rescaled vorticity equations \cite{ChenFangZhang2017,Wei2016,Palasek2026} are
\begin{equation}\label{eq:JO}
 (D_t-\mathcal L)\Om=-2\frac{u^\theta}{r}J,\qquad
 (D_t-\mathcal L)J=(\omega^r\partial_r+\omega^z\partial_z)g .
\end{equation}
Note that the drift contributes zero to each $L^2$ identity because
$\partial_r(ru^r)+\partial_z(ru^z)=0$. 

In view of the energy identities in \cite[Lemma~2.1]{Palasek2026}, we have 
\begin{equation}\label{eq:identities}
 \begin{aligned}
 \frac{\mathrm{d}}{\mathrm{d}t}\|\Om\|_2^2+2\|\grad\Om\|_2^2
           +4\pi\|\Om(t,0,\cdot)\|_{L_z^2}^2&=T_1,\\
 \frac{\mathrm{d}}{\mathrm{d}t}\|J\|_2^2+2\|\grad J\|_2^2
           +4\pi\|J(t,0,\cdot)\|_{L_z^2}^2&=2T_2,
 \end{aligned}
\end{equation}
where
\begin{equation}\label{eq:interactions}
 \begin{aligned}
 T_1&=-4\int \frac{u^\theta}{r}J\Om\dd\mu,\\
 T_2&=\int u^\theta
    \bigl(\partial_z J\,\partial_r g-\partial_r J\,\partial_z g\bigr)
          \dd\mu .
 \end{aligned}
\end{equation}

Moreover, $g$ satisfies the following identity and estimates
\begin{equation}\label{eq:elliptic}
 \mathcal Lg=\partial_z\Om,\qquad
 \|\grad g\|_2\le\|\Om\|_2,\qquad
 \|\grad^2g\|_2\le\|\partial_z\Om\|_2.
\end{equation}
See, for example, \cite[Lemma~2.1]{Wei2016} and
\cite[Lemma~2.2]{Palasek2026}.

\subsection{The criterion with free coefficients}
Palasek \cite[Proposition~5.1]{Palasek2026} writes $M$ for $\Gmax$.
Replacing $r\dd r\dd z$ by $\mathrm{d}\mu$ multiplies $\lambda$ and
$M_1$ by $c=\sqrt{2\pi}$, $M_0$ by $c^4$, and every term in
\eqref{eq:Hardy} and \eqref{eq:stretch} by $c^2$. Thus taking
$K_{\mathrm P}=K/c>0$ in \cite{Palasek2026} preserves the radius in
\eqref{eq:cutoff} and both conditions in \eqref{eq:two}.

\begin{prop}[{\cite[Proposition~5.1]{Palasek2026}}]\label{prop:energy}
For each $C_1\ge1$, there are constants $\cP,C_0>0$ depending only
on $C_1$ with the following property. Let
$0<\eps\le 1/2$, $r_0>0$, $K\ge1$, $L\ge\eps$ and $\Sigma\ge0$.
Define
\begin{equation}\label{eq:cutoff}
 r_1(t)=\min\left\{r_0,\frac{\eps K}{\lambda(t)}\right\},
\end{equation}
with the quotient interpreted as $+\infty$ if $\lambda(t)=0$.
Suppose that, for every $0<t<\Tmax$, the following estimates hold
with $r_1=r_1(t)$. For $h\in\{J(t),\Om(t)\}$ assume that
\begin{equation}\label{eq:Hardy}
 \int\frac{|u^\theta|}{r}|h|^2\dd\mu
 \le L\|\partial_r h\|_2^2+
       C_1\frac{L+\Gmax}{r_1^2}\int_{r\ge r_1/2}|h|^2\dd\mu ,
\end{equation}
and assume that the stretching term satisfies
\begin{equation}\label{eq:stretch}
 \begin{aligned}
 |T_2|\le{}& C_1\bigl(\Sigma\|\partial_r J\|_2+
                     \eps\|\partial_z J\|_2\bigr)\|\partial_z\Om\|_2\\
       &+C_1\frac{\Gmax}{r_1}
            \|\grad J\|_{2,\{r\ge r_1\}}\|\grad g\|_{2,\{r\ge r_1\}} .
 \end{aligned}
\end{equation}
If, in addition,
\begin{equation}\label{eq:two}
 (\Sigma^2+\eps^2)L^2\le\cP,\qquad
 K\ge C_0\eps^{-5}\max\{M_0^{1/4},r_0^{-1/2}M_1\},
\end{equation}
then $\Tmax=\infty$.
\end{prop}
\section{Circulation estimates on a moving annulus}\label{sec:annuli}

Fix $a>0$ and $S\ge1$, and abbreviate $B=\mathcal Q(a,S)$.
Choose
\begin{equation}\label{eq:scale}
 r_0=e^{-a},\qquad K=e^S,\qquad
 \eps=\left(\tfrac12 B+S^{-4}\right)^{1/2}.
\end{equation}
In this section, $\eps$ is a parameter in the definition of the
inner radius. Its choice gives $B\le2\eps^2$ and $\eps\ge S^{-2}$,
without any smallness assumption on the pointwise values of
$\Gamma$. We will verify \eqref{eq:Hardy} and \eqref{eq:stretch}
with the time-independent coefficients
\begin{equation}\label{eq:LS}
 L=\eps(1+S)+\frac{S^{3/2}}{\sqrt3}\sqrt B,
 \qquad \Sigma=\eps.
\end{equation}

\subsection{Two radial integrals at fixed time and height}

Fix $0<t<\Tmax$ and use $\lambda=\lambda(t)$ from
\eqref{eq:lambda} and $r_1=r_1(t)$ from \eqref{eq:cutoff}. Set
\begin{equation}\label{eq:rho}
 \rho=\min\left\{r_1,\frac{\eps}{\lambda}\right\},\qquad
 d=\log\frac{r_1}{\rho},\qquad x_1=\log\frac1{r_1}.
\end{equation}
We take $\rho=r_1=r_0$ when $\lambda=0$. Then it is easy to check that
\begin{equation}\label{eq:geometry}
 \rho\lambda\le\eps,\qquad x_1\ge a,\qquad 0\le d\le S.
\end{equation}

Now, for each $z\in\R$, define
\begin{equation}\label{eq:moments}
 P_t(z)=\int_0^{r_1}|\Gamma(t,r,z)|\log\frac{r_1}{r}
                            \frac{\mathrm{d}r}{r},\qquad
 Q_t(z)=\int_0^{r_1}|\Gamma(t,r,z)|^2\frac{\mathrm{d}r}{r}.
\end{equation}

\begin{lemma}\label{lem:moments}
For every $t\in(0,\Tmax)$, the choices in
\eqref{eq:scale}--\eqref{eq:rho} yield
\begin{equation}\label{eq:PQbound}
 \sup_z P_t(z)\le L,\qquad
 \sup_z Q_t(z)\le \eps^2+B\le3\eps^2 .
\end{equation}
\end{lemma}

\begin{proof}
First we give the estimate at small radii, using the argument of
\cite[Lemma~13]{Chang2026} with $\|u^\theta/r\|_2$ retained in
the definition of $\lambda$. For fixed $r>0$, we have
$\partial_z u^\theta=-rJ$ and $u^\theta(t,r,z')\to0$ as
$z'\to-\infty$. Therefore
$$
 |u^\theta(t,r,z)|^2\le
 2r\int_{\R}|u^\theta(t,r,z')J(t,r,z')|\dd z'.
$$
Integrating with respect to $\mathrm{d}r/r$ and using
Cauchy--Schwarz with measure $\mathrm{d}\mu=2\pi r\dd r\dd z$ gives
\begin{equation}\label{eq:inner}
 \int_0^\infty|u^\theta(t,r,z)|^2\frac{\mathrm{d}r}{r}
 \le \frac{1}{\pi}\int\left|\frac{u^\theta}{r}\right||J|\dd\mu
 \le \frac{\lambda^2}{\pi}.
\end{equation}
Thus $\lambda=0$ implies $u^\theta=0$. For $R>0$, Cauchy--Schwarz and \eqref{eq:inner} give
\begin{equation}\label{eq:V}
 \begin{aligned}
& V_z(R):=\int_0^R|\Gamma(t,r,z)|\frac{\mathrm{d}r}{r}
  =\int_0^R|u^\theta(t,r,z)|\dd r
  \le \frac{\lambda}{\sqrt{\pi}}\left(\int_0^R r\dd r\right)^{1/2}
  =\frac{R\lambda}{\sqrt{2\pi}}\le R\lambda,\\
&\text{and}\quad \int_0^R|\Gamma(t,r,z)|^2\frac{\mathrm{d}r}{r}
  \le R^2\int_0^R |u^\theta(t,r,z)|^2\frac{\mathrm{d}r}{r}
  \le \frac{R^2\lambda^2}{\pi}.
 \end{aligned}
\end{equation}

Split $P_t(z)=\Pcore+\Pann$ and $Q_t(z)=\Qcore+\Qann$ at $\rho$.
For $0<r<\rho$, write $\log(r_1/r)=d+\int_r^\rho\frac{\mathrm{d}r'}{r'}$.
A direct computation after using \eqref{eq:geometry} and \eqref{eq:V} gives
\begin{equation}\label{eq:Pcore}\begin{aligned}
 \Pcore=\int_0^{\rho}|\Gamma(t,r,z)|\log\frac{r_1}{r}
                            \frac{\mathrm{d}r}{r}&=dV_z(\rho)+\int_0^{\rho}|\Gamma(t,r,z)|\int_r^\rho \frac{\mathrm{d}r'}{r'}\frac{\mathrm{d}r}{r}\\[8pt]
                           &=dV_z(\rho)+\int_0^\rho V_z(r')\frac{\mathrm{d}r'}{r'}\\[8pt]
       &\le (d+1)\rho\lambda\le(1+S)\eps .
\end{aligned}\end{equation}
By \eqref{eq:V} with $R=\rho$ and \eqref{eq:geometry},
\begin{equation}
 \Qcore=\int_0^\rho|\Gamma(t,r,z)|^2\frac{\mathrm{d}r}{r}
 \le \frac{\rho^2\lambda^2}{\pi}
 \le \frac{\eps^2}{\pi}\le\eps^2.
\end{equation}
On the annulus, put $y=\log(r_1/r)$, so $r=e^{-(x_1+y)}$.
Keeping $t,z$ fixed, by \eqref{eq:geometry}, we find
\begin{equation}\label{eq:Qann}
 \Qann=\int_{\rho}^{r_1}|\Gamma(t,r,z)|^2\frac{\mathrm{d}r}{r}=\int_0^d G(t,x_1+y,z)^2\dd y
       \le \int_{x_1}^{x_1+S} G(t,s,z)^2\dd s\le B.
\end{equation}
 Moreover,
\begin{equation}\label{eq:Pann}\begin{aligned}
 \Pann&=\int_{\rho}^{r_1}|\Gamma(t,r,z)|\log\frac{r_1}{r}
                            \frac{\mathrm{d}r}{r}=\int_0^d yG(t,x_1+y,z)\dd y\\[8pt]
 &\le\left(\int_0^d y^2\dd y\right)^{1/2}\sqrt{\Qann}
 \le\frac{S^{3/2}}{\sqrt3}\sqrt B .
\end{aligned}\end{equation}
Both annular integrals vanish if $d=\log\frac{r_1}{\rho}=0$. Adding the inner and
annular estimates and then taking the supremum in $z$ proves
\eqref{eq:PQbound}.
\end{proof}

\subsection{The truncated Hardy estimate}

\begin{lemma}\label{lem:hardy}
Under \eqref{eq:scale}, the estimate \eqref{eq:Hardy} holds with
$L$ from \eqref{eq:LS} and an absolute constant $C_1$, for every
smooth real axisymmetric scalar $h\in H^1(\R^3)$.
\end{lemma}

\begin{proof}
We use the cutoff argument of \cite[Lemma~2.3]{Wei2016} and
\cite[Lemma~3.1]{Palasek2026}.
Firstly, we choose a smooth function $\chi_0:[0,\infty)\to[0,1]$ equal to one
on $[0,1/2]$ and zero on $[1,\infty)$. Write
$\chi(r)=\chi_0(r/r_1)$ and $f=\chi h$. Since $f(r_1,z)=0$,
for $0<r<r_1$, we have
$$
\begin{aligned}
 |f(r,z)|^2
 &=\left|\int_r^{r_1}(\partial_r f)(r',z)\dd r'\right|^2\le \left(\int_r^{r_1}\frac{\mathrm{d}r'}{r'}\right)
        \left(\int_r^{r_1}|(\partial_r f)(r',z)|^2r'\dd r'\right)\\[6pt]
 &\le \log\frac{r_1}{r}\int_0^{r_1}|(\partial_r f)(r',z)|^2r'\dd r' .
\end{aligned}
$$
Using $(|u^\theta|/r)\dd\mu=2\pi|\Gamma|\dd r\dd z/r$ and the
definition of $P_t(z)$ in \eqref{eq:moments}, we integrate first
in $r$ at each fixed $z$ to obtain
\begin{equation}\label{eq:compact}
 \begin{aligned}
 \int\frac{|u^\theta|}{r}|f|^2\dd\mu
 &\le 2\pi\int_\R P_t(z)
        \left(\int_0^{r_1}|(\partial_r f)(r',z)|^2r'\dd r'\right)\dd z\\[8pt]
 &\le \bigl(\sup_z P_t(z)\bigr)\|\partial_r f\|_2^2
 \le L\|\partial_r f\|_2^2 .
 \end{aligned}
\end{equation}

\noindent Expanding the square
and integrating the mixed term by parts gives
$$
\begin{aligned}
 \|\partial_r(\chi h)\|_2^2
 &=\int\chi^2|\partial_r h|^2\dd\mu+\int|\chi'|^2|h|^2\dd\mu
    +2\pi\iint r\chi\chi'\partial_r(|h|^2)\dd r\dd z\\[6pt]
 &=\int\chi^2|\partial_r h|^2\dd\mu
   -2\pi\iint\chi\,\partial_r(r\chi')|h|^2\dd r\dd z .
\end{aligned}
$$
Indeed, $\partial_r(r\chi\chi')=r|\chi'|^2+\chi\partial_r(r\chi')$,
and $\chi'$ is supported in $[r_1/2,r_1]$. On this interval
$|\partial_r(r\chi')|\le C/r_1$ and $1/r\le2/r_1$. Hence
$$
 \|\partial_r(\chi h)\|_2^2
 \le\|\partial_r h\|_2^2+
     \frac{C}{r_1^2}\int_{r_1/2\le r\le r_1}|h|^2\dd\mu .
$$
On the support of $1-\chi^2$, \eqref{eq:maximum} implies
$|u^\theta|/r=|\Gamma|/r^2\le4\Gmax/r_1^2$. Combining this bound
with \eqref{eq:compact} proves \eqref{eq:Hardy}.
\end{proof}
\subsection{The maximal trace at exponent two}\label{sec:trace}

The estimate in \cite[Lemma~3.2]{Palasek2026} controls
$\sup_{r>0}\|\partial_z v(r,\cdot)\|_{L_z^2}$.
To use \eqref{eq:PQbound} at each fixed height $z$, we need
the radial supremum inside the $z$-integral. Moreover, the
determinant in \eqref{eq:interactions} satisfies
$$
 \bigl|\partial_z J\,\partial_r g-\partial_r J\,\partial_z g\bigr|
 \le |\grad J|\,|\grad g|.
$$
We therefore use the following maximal trace estimate for the
full gradient.

\begin{lemma}[{\cite[Theorem~1]{Chang2026}}]\label{lem:trace}
For every smooth real-valued axisymmetric scalar $v\in H^2(\R^3)$, we have
\begin{equation}\label{eq:trace}
 \left(2\pi\int_\R\sup_{r>0}|\grad v(r,z)|^2\dd z\right)^{1/2}
 \le C_{\rm tr}\|\grad^2 v\|_2,
\end{equation}
where $C_{\rm tr}>0$ is an absolute constant.
For every real-valued axisymmetric $v\in H^2(\R^3)$, the same
estimate holds with the essential supremum in $r$.
\end{lemma}

\begin{proof}
First suppose that $v\in C_c^\infty(\R^3)$ is axisymmetric.
Since $v$ is axisymmetric, the vanishing first angular
moment condition in \cite[(6)]{Chang2026} is automatically
satisfied. Therefore, applying \cite[Theorem~1]{Chang2026} with
$m=2$, $n=1$ and $p=2$ yields \eqref{eq:trace}.

For a general axisymmetric $v\in H^2(\R^3)$, we use spherically
symmetric cutoffs and mollifiers in $\R^3$ to construct a sequence
of axisymmetric functions $v_k\in C_c^\infty(\R^3)$ converging
to $v$ in $H^2(\R^3)$.
After passing to a subsequence, we may assume that
$\grad v_k(r,z)\to\grad v(r,z)$ for almost every $z\in\R$
and almost every $r>0$.
Thus, for almost every $z\in\R$,
$$
 \operatorname*{ess\,sup}_{r>0}|\grad v(r,z)|^2
 \le \liminf_{k\to\infty}\sup_{r>0}|\grad v_k(r,z)|^2.
$$
Fatou's lemma and the convergence of $\grad^2v_k$ in $L^2$
give the desired estimate. For smooth $v$, the essential
supremum agrees with the supremum by continuity in $r$.
\end{proof}

Applying the oddness argument used in Section~\ref{sec:preliminaries}
for $J$ and $\Om$ to the first Cartesian component $u_1$, we see that
$g=u^r/r$ extends smoothly across the axis.
Since $|g|\le|\grad u|$, we have
$g\in L^2(\R^3)$. Together with \eqref{eq:elliptic}, this gives
$g\in H^2(\R^3)$ at every positive time. Applying \eqref{eq:trace}
to $g$ and using \eqref{eq:elliptic}, we obtain
$$
 \left(2\pi\int_\R\sup_{r>0}|\grad g(r,z)|^2\dd z\right)^{1/2}
 \le C_{\rm tr}\|\grad^2g\|_2
 \le C_{\rm tr}\|\partial_z\Om\|_2.
$$

\subsection{The stretching estimate}

\begin{lemma}\label{lem:stretch}
For the parameters in \eqref{eq:scale} and \eqref{eq:LS},
\eqref{eq:stretch} holds with an absolute constant $C_1$.
\end{lemma}

\begin{proof}
For the inner region we use the argument underlying the weighted
estimate in \cite[Lemma~12, (46)--(47)]{Chang2026}. In our notation,
Chang's coefficient $K_2(r_1)$ equals $\sup_z Q_t(z)$.
Lemma~\ref{lem:moments} bounds this quantity by $3\eps^2$ using
the core estimate and the moving-annulus bound \eqref{eq:Qann}.

Decompose $T_2=I_{\rm in}+\Iout$ in \eqref{eq:interactions}
at $r=r_1$. It is easy to check that the determinant in that formula is bounded in
absolute value by $|\grad J||\grad g|$. For the inner term, we first
integrate in $r$ at each fixed height $z$ to obtain
\begin{equation}\label{eq:weightedtrace}
 \begin{aligned}
 \int_{r<r_1}|u^\theta|^2|\grad g|^2\dd\mu
 &=2\pi\int_\R\int_0^{r_1}|\Gamma(t,r,z)|^2|\grad g(r,z)|^2
                                  \frac{\mathrm{d}r}{r}\dd z\\[6pt]
 &\le 2\pi\int_\R Q_t(z)\sup_{r>0}|\grad g(r,z)|^2\dd z\\[6pt]
 &\le 3\eps^2 C_{\rm tr}^2\|\grad^2g\|_2^2
 \le 3\eps^2 C_{\rm tr}^2\|\partial_z\Om\|_2^2.
 \end{aligned}
\end{equation}
Here we have used Lemmas~\ref{lem:moments} and~\ref{lem:trace}
together with \eqref{eq:elliptic}. By the Cauchy--Schwarz inequality,
axisymmetry and the fact that $\Sigma=\eps$, we obtain
$$
 |I_{\rm in}|\le 2 C_{\rm tr}\eps\|\grad J\|_2\|\partial_z\Om\|_2
 \le 2 C_{\rm tr}\bigl(\Sigma\|\partial_rJ\|_2+
                 \eps\|\partial_zJ\|_2\bigr)\|\partial_z\Om\|_2.
$$
On $r\ge r_1$, using the maximum principle \eqref{eq:maximum} yields
$$
 |\Iout|\le \frac{\Gmax}{r_1}
           \|\grad J\|_{2,\{r\ge r_1\}}\|\grad g\|_{2,\{r\ge r_1\}} .
$$
This together with the estimate of $|I_{\rm in}|$ proves \eqref{eq:stretch}.
\end{proof}

\section{Proof of the regularity criterion}\label{sec:proof}
Choose $C_1\ge1$ large enough for Lemmas~\ref{lem:hardy}
and~\ref{lem:stretch} and for the estimates in
\cite[Lemmas~3.1 and 4.1]{Palasek2026}. Fix the corresponding
constants $\cP,C_0$ in Proposition~\ref{prop:energy}.
With a common sufficiently small choice of $\cP$, the convention
in \cite[Section~5.2]{Palasek2026} allows us to take
\begin{equation}\label{eq:constants}
           c_*=(\cP/2)^{1/4},\qquad \eta_*=c_*^2 .
\end{equation}
Now, we are ready to prove the main results.
\subsection{Proof of the two criteria}

\begin{proof}[Proof of Theorem~\ref{thm:main}]
\textit{Part \textup{(i)}.}
Fix one pair $a>0$, $S\ge S_0$ satisfying \eqref{eq:finite}.
We specify the absolute lower bound $S_0$ below. Write
\begin{equation}\label{eq:qX}
 B=\mathcal Q(a,S),\qquad q=q(a,S):=S^{3/2}B .
\end{equation}
Choose $r_0,K,\eps,L,\Sigma$ as in \eqref{eq:scale} and
\eqref{eq:LS}. For every $t\in(0,\Tmax)$, it follows from
\eqref{eq:cutoff}, \eqref{eq:rho} and \eqref{eq:geometry} that
\begin{equation}\label{eq:containment}
 [\rho(t),r_1(t)]\subseteq[e^{-S}r_1(t),r_1(t)],
 \qquad r_1(t)\le e^{-a}.
\end{equation}
Thus the same $B$ controls \eqref{eq:Qann} at all times. Now, 
Lemmas~\ref{lem:hardy} and~\ref{lem:stretch} give
\eqref{eq:Hardy} and \eqref{eq:stretch} with the fixed coefficients
$L$ and $\Sigma$ defined in \eqref{eq:LS}, where $\eps$ is given
by \eqref{eq:scale}. It remains to check the parameter bounds \eqref{eq:two} in
Proposition~\ref{prop:energy}.

To verify the first bound in \eqref{eq:two}, set
$$
 \alpha=S^{3/4}\eps=(q/2+S^{-5/2})^{1/2},
 \qquad \beta=S^{-1/2}(1+S^{-1})\alpha .
$$
Then $S^{-3/4}L=\sqrt{q/3}+\beta$. Since $\Sigma=\eps$, the
product in \eqref{eq:two} is exactly
\begin{equation}\label{eq:expand}
 \begin{aligned}
 (\Sigma^2+\eps^2)L^2=2\eps^2 L^2
 =\bigl(q+2S^{-5/2}\bigr)\bigl(\sqrt{q/3}+\beta\bigr)^2
   =\frac{q^2}{3}+\mathcal R_S,&\\[6pt]
 \text{with}\quad\mathcal R_S
 =\frac{2q}{3}S^{-5/2}
   +\bigl(q+2S^{-5/2}\bigr)
       \bigl(2\sqrt{q/3}\,\beta+\beta^2\bigr).&
 \end{aligned}
\end{equation}
Since $0\le q\le\eta_*$ and $S\ge1$, we have
$0\le\beta\le 2\sqrt{\eta_*/2+1}\,S^{-1/2}$ and hence
$0\le\mathcal R_S\le C S^{-1/2}$ with an absolute constant $C$.
By \eqref{eq:constants}, $q^2/3\le\eta_*^2/3=\cP/6$.
We may therefore choose $S_0\ge1$ so large that
$0<\eps\le1/2$ and $(\Sigma^2+\eps^2)L^2\le\cP$
whenever $S\ge S_0$ and $q\le\eta_*$. Also $L\ge\eps$ by \eqref{eq:LS}.

For the second bound in \eqref{eq:two}, use $K=e^S$,
$\eps\ge S^{-2}$ and the first inequality in \eqref{eq:finite}
to obtain
\begin{equation}\label{eq:exterior}
 \frac{C_0\eps^{-5} X(a)}{K}
 \le C_0 S^{10} e^{-S}X(a)
 \le C_0 S^{10} e^{-S/4}\le1
\end{equation}
after increasing $S_0$ once more. The choice of $S_0$ is
independent of $a$ and the initial data, and the argument includes
$B=0$. Consequently, Proposition~\ref{prop:energy} now gives $\Tmax=\infty$.

\smallskip\noindent
\textit{Part \textup{(ii)}.}
Fix $S\ge S_*(u_0)$ satisfying \eqref{eq:main} and take $a=S$.
For $S\ge S_0$, the data constraint in part~\textup{(i)} becomes
$$
 \begin{aligned}
 X(S)\le e^{3S/4}
 &\quad\Longleftrightarrow\quad
 M_0\le e^{3S}\ \text{ and }\ M_1\le e^{S/4}\\
 &\quad\Longleftrightarrow\quad
 S\ge\max\{\tfrac13\log^+ M_0,4\log^+ M_1\}.
 \end{aligned}
$$
This holds by the definition of $S_*(u_0)$ in \eqref{eq:main}. The other inequality in
\eqref{eq:finite} is precisely \eqref{eq:main}, since
$\mathcal Q(S,S)=\Qt(S)$. Part~\textup{(ii)} now follows from
part~\textup{(i)}, completing the proof.
\end{proof}

\begin{rmk}\label{rmk:width}
For fixed $a>0$, the least width allowed by the data constraint
and $S\ge S_0$ in part~\textup{(i)} is
$$
 S_{\min}(a)=\max\{S_0,\tfrac43\log^+X(a)\}.
$$
Since $S^{3/2}\mathcal Q(a,S)$ is nondecreasing in $S$ for
fixed $a$, the integral bound holds at some admissible width
if and only if it holds at $S=S_{\min}(a)$.
This reduction does not apply to part~\textup{(ii)}, because increasing
$S$ in $\mathcal Q(S,S)$ lengthens the intervals and restricts
their left endpoints at the same time. In Section~\ref{sec:first}, we will
illustrate why the choice of $S$ matters.
\end{rmk}

\noindent\textit{Equivalence under Navier--Stokes scaling.}
The two parts of Theorem~\ref{thm:main} are equivalent up to scaling.
Given $a>0$ and $S\ge S_0$, set $\sigma=e^{S-a}$ and
$u_\sigma(t,y)=\sigma u(\sigma^2t,\sigma y)$. Its maximal existence
time is $\Tmax/\sigma^2$. We use subscripts on $\mathcal Q$ and $X$
to specify the solution.
Since $\Gamma_\sigma(t,r,z)=\Gamma(\sigma^2t,\sigma r,\sigma z)$,
the change of variables $s\mapsto s-\log\sigma$ gives
$$
 \mathcal Q_{u_\sigma}(S,S)
 =\mathcal Q_u(S-\log\sigma,S)=\mathcal Q_u(a,S).
$$
The $L^2$ norm of $u_0$ scales by $\sigma^{-1/2}$ and those of $J_0$
and $\Om_0$ by $\sigma^{3/2}$, while $\|\Gamma_0\|_\infty$ is
invariant. Hence \eqref{eq:M1} gives
$$
 M_{0,\sigma}=M_0,\qquad M_{1,\sigma}=\sigma^{-1/2}M_1,\qquad
 X_{u_\sigma}(S)=\max\{M_0^{1/4},e^{a/2}M_1\}=X_u(a).
$$
Thus \eqref{eq:finite} for $u$ at $(a,S)$ is precisely
\eqref{eq:main} for $u_\sigma$ at $S$, including the lower bound
on $S$. This proves part~\textup{(i)} from part~\textup{(ii)}.
The converse follows by taking $a=S$. The two-parameter formulation
allows us to prescribe the base radius while keeping the original
normalization of the solution.

\subsection{A dyadic condition at one base radius}

The freedom to choose the width independently of the base radius
in Theorem~\ref{thm:main}\textup{(i)} gives the following
counterpart of \eqref{eq:chang} for the unforced problem.

\begin{cor}\label{cor:chang}
Let $Z(a)=e+M_0^{2/3}+e^aM_1^2$. There exists an absolute
constant $c_{\rm d}>0$ such that if, for some $a>0$,
\begin{equation}\label{eq:dyadicdata}
          D(a)\le c_{\rm d}\bigl[\log Z(a)\bigr]^{-5/4},
\end{equation}
then $\Tmax=\infty$.
\end{cor}

\begin{proof}
Take $S=\max\{S_0,2\log Z(a)\}$. Then we have
$$X(a)=\max\{M_0^{1/4},e^{a/2}M_1\}\le Z(a)\le e^{S/2}$$ and $S\le (S_0+2)\log Z(a)$.
For fixed $(t,z)$ and $x\ge a$, we cover $[x,x+S]$ by
$\lceil S/\ell\rceil$ intervals of length $\ell=\log 2$, each
with left endpoint at least $x$. Applying \eqref{eq:dyadnorm}
on each interval and taking the supremum over $t$, $z$ and
$x\ge a$, we obtain from \eqref{eq:windows} that
$$
S^{3/2}\mathcal Q(a,S)\le S^{3/2}\left\lceil S/\ell\right\rceil D(a)^2
 \le (1+\ell^{-1})(S_0+2)^{5/2}c_{\rm d}^2.
$$
Choosing $c_{\rm d}$ sufficiently small so that the last expression
is at most $\eta_*$ gives \eqref{eq:finite}. Therefore, Theorem~\ref{thm:main}\textup{(i)}
yields $\Tmax=\infty$.
\end{proof}

For the choice of constants in \cite[(56)--(57)]{Chang2026}
with zero forcing and $r_0=e^{-a}$, the argument $B_1+B_2e^a$
of the logarithm in \eqref{eq:chang} is comparable to
$$
 e+(1+\Gmax^2)\|u_0\|_2^2
       \left((\|J_0\|_2^2+\|\Om_0\|_2^2)^{1/3}+e^a\right),
$$
which, after a direct computation, is comparable to $Z(a)$ by the definitions of $M_0$ and $M_1$ in \eqref{eq:M1}. Thus \eqref{eq:dyadicdata}
recovers the dependence on the data in Chang's unforced
condition, up to the choice of the small constant $c_{\rm d}$.
Here the choice $S=\max\{S_0,2\log Z(a)\}$ allows us to keep
the prescribed base radius $e^{-a}$. In part~\textup{(ii)} of
Theorem~\ref{thm:main}, however, the same parameter determines
both the base radius and the logarithmic width.

\section{Comparison of the hypotheses and sparse profiles}\label{sec:examples}

We compare the hypotheses of Theorem~\ref{thm:main} on nonnegative
measurable profiles, keeping the data parameters fixed. For a radial
profile $f$ in the variable $s=\log(1/r)$, set
\begin{equation}\label{mf}
 \begin{aligned}
 Q_f(a,S)&=\sup_{x\ge a}\int_x^{x+S}f(s)^2\dd s,
 & Q_f(S)&=Q_f(S,S),\\[6pt]
 q_{a,S}(f)&=S^{3/2}Q_f(a,S),
 & q_S(f)&=S^{3/2}Q_f(S).
 \end{aligned}
\end{equation}
We write $D_f(a)=Q_f(a,\ell)^{1/2}$, where $\ell=\log 2$, and
use $\Arem(f)$ and $\Brem(f)$ for the quantities in
\eqref{eq:remark} with $w$ replaced by $f$, and denote the indicator
of $E$ by $\ind_E$. Profiles specified only for large $s$ are
extended to smaller positive $s$ by bounded nonnegative values.

If $w(s)\le f(s)$ for $s\ge a$, then
$S^{3/2}\mathcal Q(a,S)\le q_{a,S}(f)$. In particular, when $a=S$,
$$
 S^{3/2}\Qt(S)\le S^{3/2}Q(S)\le q_S(f).
$$
Thus it suffices to find one $S\ge S_*(u_0)$ for which the
envelope bound $w\le f$ holds on $[S,\infty)$ and
$q_S(f)\le\eta_*$. The profiles need not arise from solutions.
Lower bounds for a profile need not hold for a circulation
bounded above by that profile.

\subsection{Basic estimates and exceptional sets}\label{sec:basic}

Let $f_0(s)=c_*s^{-5/4}$ for $s\ge1$. Since $f_0$ is decreasing,
the supremum in $Q_{f_0}(S)$ is attained at $x=S$ for $S\ge1$.
Consequently,
\begin{equation}\label{eq:baseline}
 q_S(f_0)=c_*^2 S^{3/2}\int_S^{2S}s^{-5/2}\dd s
         =\kappa c_*^2,\qquad
 \kappa=\tfrac23(1-2^{-3/2})<1.
\end{equation}
For $f=f_0+v$ with $v\ge0$, we apply the $L^2$ triangle inequality
on each interval $[x,x+S]$ and then take the supremum over $x\ge S$.
This gives
\begin{equation}\label{eq:stability}
 \sqrt{q_S(f)}\le\sqrt{q_S(f_0)}+\sqrt{q_S(v)}
               =\sqrt\kappa\,c_*+\sqrt{q_S(v)}.
\end{equation}
Since $\eta_*=c_*^2$ by \eqref{eq:constants}, we obtain
\begin{equation}\label{eq:peakbudget}
 \delta_*=(1-\sqrt\kappa)c_*>0,\qquad
 q_S(v)\le\delta_*^2\quad\Longrightarrow\quad q_S(f)\le\eta_* .
\end{equation}

We can also let the exceptional radii vary with time and height.
In the following statement, $|E|$ denotes Lebesgue measure in the
logarithmic coordinate $s$.

\begin{cor}[Exceptional sets depending on time and height]\label{cor:exceptional}
Let $u_0$ and $u$ be as in Theorem~\ref{thm:main}. For
$S\ge S_*(u_0)$, set
$$
 E_{t,z}=\{s\ge S:G(t,s,z)>c_*s^{-5/4}\},\qquad
 m_S=\sup_{t,z}\sup_{x\ge S}|E_{t,z}\cap[x,x+S]|.
$$
If, for one such $S$,
$$
 \Gmax^2 S^{3/2}m_S\le\delta_*^2,
$$
where $\delta_*$ is given by \eqref{eq:peakbudget}, then
$\Tmax=\infty$.
\end{cor}

\begin{proof}
Fix $t,z$ and $x\ge S$. By \eqref{eq:maximum} and the definition
of $E_{t,z}$,
$$
 G(t,s,z)\le f_0(s)+\Gmax\ind_{E_{t,z}}(s)
 \qquad(s\ge S).
$$
The triangle inequality on $[x,x+S]$ gives
$$
 \left(\int_x^{x+S}G(t,s,z)^2\dd s\right)^{1/2}
 \le Q_{f_0}(S)^{1/2}
      +\Gmax |E_{t,z}\cap[x,x+S]|^{1/2}.
$$
Taking the supremum over $t,z,x$ and using \eqref{eq:baseline},
we obtain
$$
 S^{3/4}\Qt(S)^{1/2}
 \le\sqrt{\kappa}\,c_*+\Gmax S^{3/4}m_S^{1/2}
 \le\sqrt{\kappa}\,c_*+\delta_*=c_*.
$$
Since $c_*^2=\eta_*$, Theorem~\ref{thm:main}\textup{(ii)} applies.
\end{proof}

Corollary~\ref{cor:exceptional} controls each $E_{t,z}$ separately.
However, if we replace $G(t,s,z)$ by the profile $H_p(s,z)$ from
Example~\ref{ex:llz} in the definition of $E_{t,z}$, then the union
$\bigcup_{t,z}E_{t,z}$ contains all sufficiently large $s$.

We now return to radial profiles and examine the relation between
$q_S(f)$ and $\Brem(f)$. For $x\ge S$, the inclusion
$[x,x+S]\subseteq[x,2x]$ gives
\begin{equation}\label{eq:intervalcompare}
 S^{3/2}\int_S^{2S}f(s)^2\dd s
 \le q_S(f)\le \sup_{x\ge S}
 \left(\frac{S}{x}\right)^{3/2}
 \left(x^{3/2}\int_x^{2x} f(s)^2\dd s\right).
\end{equation}
The left-hand side of \eqref{eq:intervalcompare} has upper limit
$\Brem(f)$ as $S\to\infty$. Since $(S/x)^{3/2}\le1$ for $x\ge S$,
the right-hand side is bounded by
$\sup_{x\ge S}x^{3/2}\int_x^{2x}f(s)^2\dd s$, which tends to
$\Brem(f)$ by \eqref{eq:remark}. Thus
$$
 \limsup_{S\to\infty}q_S(f)=\Brem(f).
$$
In particular, $\Brem(f)<\eta_*$ suffices for the integral bound at every
sufficiently large $S$. At a single scale, however, the factor
$(S/x)^{3/2}$ reduces the contribution of peaks at $x\gg S$.
The example below satisfies $q_S(f)\le\eta_*$ at arbitrarily
large scales even though $\Brem(f)=\infty$.

\subsection{The role of the logarithmic width}\label{sec:first}
We illustrate the freedom to choose $S$ in
Theorem~\ref{thm:main}\textup{(ii)}. We construct a profile with
widely separated peaks of order $s^{-1/2}$ for which the bound
$q_S(f)\le\eta_*$ holds at some admissible scale $S$ but fails
both at the smallest admissible scale $S_*(u_0)$ and at
arbitrarily large scales. Moreover, the same profile violates both
the conditions in \eqref{eq:remark} considered by Palasek
\cite[Remark~1.4]{Palasek2026} and the dyadic decay bound
$D_f(S)=O(S^{-5/4})$ implied by Chang's sufficient condition
\cite[(9)]{Chang2026}.

Choose $a_1>4$, $a_{j+1}=a_j^2$, $E_j=[a_j,a_j+1]$ and
$E=\bigcup_{j\ge1}E_j$. Fix any $b>0$ and put
\begin{equation}\label{eq:peaks1}
 f(s)=c_*s^{-5/4}+v(s),\qquad v(s)=b s^{-1/2}\ind_E(s),\qquad s\ge1.
\end{equation}
In the radial variable, the exceptional intervals are
$[e^{-a_j-1},e^{-a_j}]$. Choose one index $n$ and set $S=2a_n$.
Then $a_n+1<S<a_{n+1}$, and the gaps $a_{j+1}-a_j-1$
exceed $S$ for every $j\ge n+1$. Thus, each interval $[x,x+S]$
with $x\ge S$ meets at most one $E_j$, necessarily with $j\ge n+1$.
Since $s^{-1}$ is decreasing and the interval starting at
$a_{n+1}$ contains all of $E_{n+1}$, we have
$$
 Q_v(S)=b^2\int_{a_{n+1}}^{a_{n+1}+1}\frac{\mathrm{d}s}{s}
       =b^2\log(1+a_{n+1}^{-1})\le\frac{b^2}{a_{n+1}}.
$$
Using $a_{n+1}=a_n^2$, we obtain
\begin{equation}\label{eq:shortmass}
 q_{2a_n}(v)\le b^2\frac{(2a_n)^{3/2}}{a_n^2}
             =2^{3/2}b^2a_n^{-1/2}\longrightarrow0.
\end{equation}
For any fixed $b>0$, choose $n$ so large that $2a_n\ge S_*(u_0)$
and $2^{3/2}b^2a_n^{-1/2}\le\delta_*^2$. Then
\eqref{eq:peakbudget} gives $q_{2a_n}(f)\le\eta_*$.

The following two estimates show that, for a suitable fixed $b>0$
and all sufficiently large $n$, the bound $q_S(f)\le\eta_*$
holds at $S=2a_n$ but fails at both the smaller scale $S=S_*(u_0)$
and the larger scale $S=a_{n+1}$.

\textbf{Failure at a larger scale.}
Fix $b>0$ and increase the scale from $2a_n$ to
$S=a_{n+1}=a_n^2$. We may take $x=a_{n+1}$ in the supremum
in \eqref{mf}. Since $a_{n+1}>1$, the resulting interval
$[a_{n+1},2a_{n+1}]$ contains $E_{n+1}$. On this peak,
$f(s)^2\ge v(s)^2=b^2/s$ and we have
$$
 \begin{aligned}
 q_{a_{n+1}}(f)
 &=a_{n+1}^{3/2}\sup_{x\ge a_{n+1}}
      \int_x^{x+a_{n+1}} f(s)^2\dd s\ge a_{n+1}^{3/2}\int_{a_{n+1}}^{2a_{n+1}} f(s)^2\dd s\\
 &\ge b^2 a_{n+1}^{3/2}
      \int_{a_{n+1}}^{a_{n+1}+1}\frac{\mathrm{d}s}{s}
 \ge \frac{b^2 a_{n+1}^{3/2}}{a_{n+1}+1}
  \longrightarrow\infty .
 \end{aligned}
$$ Thus
$q_{2a_n}(f)\le\eta_*<q_{a_{n+1}}(f)$ for all sufficiently large $n$.

\textbf{Failure at the smallest admissible scale.}
Write $S_*=S_*(u_0)$ and keep the data fixed.
Choose an index $j$ such that $a_j\ge S_*$, which makes $x=a_j$
an admissible left endpoint in the definition of $q_{S_*}(f)$.
Since $S_*\ge1$, we have $E_j=[a_j,a_j+1]\subseteq[a_j,a_j+S_*]$.
Using $f(s)^2\ge b^2/s$ on $E_j$, we obtain
$$
 \begin{aligned}
 q_{S_*}(f)
 &=S_*^{3/2}\sup_{x\ge S_*}\int_x^{x+S_*} f(s)^2\dd s\ge S_*^{3/2}\int_{a_j}^{a_j+S_*} f(s)^2\dd s\\
 &\ge b^2 S_*^{3/2}\int_{a_j}^{a_j+1}\frac{\mathrm{d}s}{s}
 \ge \frac{b^2 S_*^{3/2}}{a_j+1}.
 \end{aligned}
$$
With $j$ fixed, choose
$$
 b>\left(\frac{\eta_*(a_j+1)}{S_*^{3/2}}\right)^{1/2}.
$$
Then $q_{S_*}(f)>\eta_*$. Keeping this $b$ fixed, we can take
$n\ge j$ so large that $2^{3/2}b^2a_n^{-1/2}\le\delta_*^2$.
By \eqref{eq:shortmass} and \eqref{eq:peakbudget}, the same
profile therefore satisfies
$$
 S_*<2a_n<a_{n+1},\qquad
 q_{2a_n}(f)\le\eta_*<
 \min\{q_{S_*}(f),q_{a_{n+1}}(f)\}
$$
for all sufficiently large $n$. Hence restricting the single-scale
condition to $S=S_*$ would exclude profiles that satisfy it at
a larger admissible scale.

Finally, we show that the same profile violates both
\eqref{eq:remark} and the dyadic decay bound
$D_f(S)=O(S^{-5/4})$.
At the peak locations we have $a_j^{3/4}f(a_j)\ge b a_j^{1/4}\to\infty$,
and $a_j^{3/2}\int_{a_j}^{2a_j}f(s)^2\dd s\ge
b^2 a_j^{3/2}/(a_j+1)\to\infty$. Thus both $\Arem(f)$ and
$\Brem(f)$ in \eqref{eq:remark} are infinite.

For the dyadic condition, if
$a_n\le S\le a_{n+1}$, the interval
$[a_{n+1},a_{n+1}+\ell]$ lies in $E_{n+1}$ because $\ell=\log 2<1$.
Thus
\begin{equation}\label{eq:dyadfail1}
 \begin{aligned}
 S^{5/2}D_f(S)^2&=S^{5/2}\sup_{x\ge S}\int_x^{x+\ell}f(s)^2\dd s\ge S^{5/2}b^2\int_{a_{n+1}}^{a_{n+1}+\ell}
                    \frac{\mathrm{d}s}{s}\\
       &\ge\frac{b^2\ell a_n^{5/2}}{a_{n+1}+\ell}\ge c_1 b^2\, a_n^{1/2}\longrightarrow\infty,
 \end{aligned}
\end{equation}
where $c_1>0$ is absolute. Thus $S^{5/4}D_f(S)\to\infty$.
The pointwise bound $f(s)=O(s^{-5/4})$ also fails, since
$a_j^{5/4}f(a_j)\ge b a_j^{3/4}\to\infty$.

The divergence of $S^{5/4}D_f(S)$ alone does not rule out
\eqref{eq:chang} at a single base radius. Example~\ref{ex:llz} gives
a different profile for which \eqref{eq:chang} fails at every base radius.

\Needspace{9\baselineskip}
\subsection{Prescribing the radial envelope}\label{sec:heights}

For a profile $F(s,z)\ge0$ measurable in $s$ at each $z$, write
$$
 \mathcal Q_F(b,L)=\sup_{x\ge b,\,z\in\R}
       \int_x^{x+L} F(s,z)^2\dd s,\qquad b,L>0.
$$
This is \eqref{eq:windows} for a time-independent profile.
For a bounded nonnegative function $h$, put
$M_h(b)=\sup_{s\ge b}h(s)$.

\begin{prop}[Arbitrary bounded radial envelopes]\label{prop:prescribed}
Let $h:(0,\infty)\to[0,M]$ be measurable, with $M<\infty$.
For every $p>0$, there is a nonnegative measurable profile
$F_{h,p}$, smooth in $z$ for each $s$, such that
$$
 \sup_{z\in\R}F_{h,p}(s,z)
   =\|F_{h,p}(s,\cdot)\|_{L^\infty(\R)}=h(s)
 \qquad(s>0)
$$
and
$$
 \mathcal Q_{F_{h,p}}(b,L)\le 2M_h(b)^2 b^{-p}
 \qquad(b,L>0).
$$
In particular, if $p>3/2$, then
$$
 S^{3/2}\mathcal Q_{F_{h,p}}(S,S)
 \le 2M^2 S^{3/2-p}\longrightarrow0
 \qquad\text{as }S\to\infty .
$$
\end{prop}

\begin{proof}
Choose $\psi\in C_c^\infty((-1,1))$ with $0\le\psi\le1$ and
$\psi(0)=1$. Extend $\psi$ by zero and set
$$
 F_{h,p}(s,z)=h(s)\psi\bigl(s^p(s-z)\bigr).
$$
Since $0\le\psi\le1$ and $\psi(0)=1$, the maximum at each $s$
is attained at $z=s$ and equals $h(s)$. Continuity in $z$ gives
the same essential supremum. Now fix $z$ and $x\ge b$.
If $s\in[x,x+L]$ and $F_{h,p}(s,z)\ne0$, then
$|s-z|<s^{-p}\le b^{-p}$. Hence
$$
 \int_x^{x+L}F_{h,p}(s,z)^2\dd s
 \le M_h(b)^2\bigl|[x,x+L]\cap[z-b^{-p},z+b^{-p}]\bigr|
 \le 2M_h(b)^2 b^{-p}.
$$
Taking the supremum and then setting $b=L=S$ proves the claim.
\end{proof}

If $h$ is given as a nonnegative element of $L^\infty(0,\infty)$,
choose a representative with $0\le h(s)\le\|h\|_\infty$ everywhere.
The pointwise identity holds for that representative.

\Needspace{10\baselineskip}
\begin{example}[Moving annuli and the Li--Liu--Zhang condition]\label{ex:llz}
Take $h\equiv A>0$ in Proposition~\ref{prop:prescribed} and write
$$
 H_p(s,z)=A\psi\bigl(s^p(s-z)\bigr),\qquad s>0,\quad z\in\R,\quad p>0.
$$
For every $p>3/2$, $H_p$ satisfies the integral condition
\eqref{eq:main} of Theorem~\ref{thm:main}\textup{(ii)} but violates
the pointwise condition of Li, Liu and Zhang~\cite[Theorem~1.1]{LiLiuZhang2026}.
We show below that a single choice of $H_2$ also violates the
conditions of Palasek, Shahmurov and Chang in Section~\ref{sec:compare}.

\smallskip
\noindent\textbf{The moving annuli.}
At fixed height $z$, the support in $s\ge S$ lies in
$[z-S^{-p},z+S^{-p}]$. Thus
$$
 S^{3/2}\mathcal Q_{H_p}(S,S)\le 2A^2 S^{3/2-p}\longrightarrow0
 \qquad(p>3/2).
$$
In particular, for $p=2$ and any $A>0$,
$$
 S^{3/2}\mathcal Q_{H_2}(S,S)\le 2A^2 S^{-1/2}\le\eta_*
 \quad\text{if }\ S\ge\max\bigl\{S_*(u_0),(2A^2/\eta_*)^2\bigr\}.
$$

\noindent\textbf{Li, Liu and Zhang.}
At each $s$ the height $z=s$ gives $H_p(s,s)=A$. Hence for every
$0<t_0<\Tmax$ the time-independent profile $H_p$ has
$$
 w_{t_0}(s)=A,\qquad W_{t_0}(N)=A\qquad(s,N>0).
$$
Thus $s^{1/4}w_{t_0}(s)\to\infty$. Since
$N^{1/4}W_{t_0}(N)=AN^{1/4}\to\infty$, even the weaker bound
$W_{t_0}(N)\le\kappa_{\rm L}N^{-1/4}$ in \cite[Remark~1.2]{LiLiuZhang2026}
fails along every sequence of integers $N\to\infty$, for any
fixed $\kappa_{\rm L}>0$.

\smallskip
\noindent\textbf{Palasek and Shahmurov.}
Taking the supremum before integration gives $f_p(s)=\sup_z H_p(s,z)=A$
and $q_S(f_p)=A^2S^{5/2}$. In particular,
$$
 s^{3/4}f_p(s)=As^{3/4}\to\infty,\qquad
 x^{3/2}\int_x^{2x} f_p(s)^2\dd s=A^2x^{5/2}\to\infty.
$$
Thus both bounds in \eqref{eq:remark} fail, as does the pointwise
bound with $k=5/4$ in \eqref{eq:logfamily}
\cite[Theorem~1.1 and Remark~1.4]{Palasek2026}.
No sequence of radii satisfies Shahmurov's lateral surface
condition~\cite[Theorem~1.1]{Shahmurov2026}, since
$$
 \liminf_{s\to\infty}\left(\frac{s}{\log s}\right)^{3/4}w_{t_0}(s)
 =\lim_{s\to\infty} A\left(\frac{s}{\log s}\right)^{3/4}=\infty .
$$

\noindent\textbf{Chang's dyadic condition.}
For $b,L>0$ define
$$
 I_p(b,L)=\mathcal Q_{H_p}(b,L)=\sup_{x\ge b,\,z\in\R}\int_x^{x+L}H_p(s,z)^2\dd s,
 \qquad D_{H_p}(b)=I_p(b,\ell)^{1/2}.
$$
For $b\ge1$ and $L\ge\ell$ we claim that
\begin{equation}\label{lower}
 \frac{\delta}{4}A^2 b^{-p}\le I_p(b,L)\le 2A^2 b^{-p},
 \qquad \delta=\min\{\ell,2^{-p}\rho\},
\end{equation}
where $0<\rho<1$ is chosen so that $\psi\ge1/2$ on $[0,\rho]$.
Indeed, at fixed $z$ the support for $s\ge b$ lies in
$[z-b^{-p},z+b^{-p}]$. For the lower bound, take $x=z=b$ and set
$I=[b,b+\delta b^{-p}]$. Since $b\ge1$ and
$\delta\le\ell<1$, we have $I\subseteq[b,b+L]$ and
$s\le2b$ for every $s\in I$. Consequently,
$$
 0\le s^p(s-b)\le (2b)^p\delta b^{-p}=2^p\delta\le\rho
 \qquad(s\in I).
$$
Thus $\psi(s^p(s-b))\ge1/2$ and hence $H_p(s,b)\ge A/2$
throughout $I$. It follows that
$$
 I_p(b,L)\ge\int_b^{b+\delta b^{-p}}H_p(s,b)^2\dd s
          \ge\frac{\delta}{4}A^2 b^{-p}.
$$
In particular,
$$
 S^{3/2} I_p(S,S)\asymp A^2 S^{3/2-p},\qquad
 D_{H_p}(S)\asymp A S^{-p/2}
 \quad(S\ge1),
$$
with constants depending only on $p$ and $\psi$.
At $p=3/2$, taking $2A^2\le\eta_*$ gives \eqref{eq:main} at every
admissible $S$ and $D_{H_p}(S)\asymp A S^{-3/4}$. Thus the exponent
$3/4$ in the bound following \eqref{eq:cover} is sharp for bounded
profiles. For $p>5/2$ we have $S^{5/4}D_{H_p}(S)\to0$, even with
a constant envelope. For $3/2<p<5/2$, however,
$$
 S^{3/2}I_p(S,S)\to0,\qquad S^{5/4}D_{H_p}(S)\to\infty .
$$

\noindent\textbf{Failure at every base radius.}
The divergence just proved concerns large $S$, whereas
Chang's condition~\cite[Corollary~3, (8)]{Chang2026} requires
\eqref{eq:chang} at just one $a>0$. Fix $B_1\ge e$,
$B_2>0$ and $c>0$ in \eqref{eq:chang}, and keep $3/2<p<5/2$.
The lower bound \eqref{lower} with $b=\max\{1,a\}$ gives
$$
 D_{H_p}(a)\ge \tfrac12\sqrt{\delta}\,A(1+a)^{-p/2}
 \qquad(a>0).
$$
Since $\log(B_1+B_2e^a)\sim a$ as $a\to\infty$ and $p/2<5/4$,
$$
 m_p:=\inf_{a\ge0}
 \frac{[\log(B_1+B_2e^a)]^{5/4}}{(1+a)^{p/2}}>0.
$$
Indeed, the quotient is positive and continuous and tends to
infinity. Choose $A>\max\{\sqrt{\eta_*},2c/(\sqrt\delta\,m_p)\}$.
Then, for every $a>0$,
$$
 [\log(B_1+B_2e^a)]^{5/4}D_{H_p}(a)
 \ge \tfrac12\sqrt{\delta}\,A m_p>c .
$$
Also $q_S(f_p)=A^2S^{5/2}>\eta_*$ for every $S\ge1$.
Thus for $p=2$ and $A$ as above, \emph{the same profile $H_2$}
satisfies \eqref{eq:main} for all sufficiently large $S$ and
violates the circulation bounds of Li--Liu--Zhang, Palasek,
Shahmurov and Chang simultaneously.

The profile $H_p$ constructed above has two limitations.
First, its maximum in $z$ is attained at
$z=s=\log(1/r)$. Thus the peaks escape to spatial infinity as
$r\to0$. Second, the profile is independent of time and satisfies
$$
 \sup_{z\in\R}H_p(s,z)=A>0
 \qquad\text{for all }s>0.
$$
Consequently, it does not tend to zero uniformly in $z$ as
$r\to0$ at any fixed time. For the strong solutions considered
in this paper, however, at each fixed $t\in(0,\Tmax)$ we have
$$
 \sup_{z\in\R}|\Gamma(t,r,z)|
 \le r\|u(t)\|_{L^\infty(\R^3)}
 \longrightarrow0
 \qquad\text{as }r\to0.
$$
We next show that both limitations can be overcome by localizing
the profile in time and height while preserving the preceding comparisons.
\end{example}

\noindent\textbf{Localization in time and height.}
We localize the peaks in height and shorten their duration near the
axis so that the associated swirl velocity has finite kinetic energy
and finite viscous dissipation. Let $0\le\chi\le1$ be smooth on
$[0,\infty)$, equal to one on $[0,\sigma]$ for some $0<\sigma<1$,
and supported in $[0,1)$. To define the velocity on all of $\R^3$,
allow $s=\log(1/r)$ to range over $\R$. Choose a smooth function
$\tau:\R\to[1/2,\infty)$ equal to $s$ for $s\ge1$ and to $1/2$
for $s\le1/2$, and choose a smooth cutoff $0\le\zeta(s,z)\le1$ equal
to one for $s\ge0$, $0\le z\le2$, and zero for $s\le-1$ or
$|z|\ge3$. For $0<t<1$, set
$$
 \widehat H_p(t,s,z)=
 \begin{cases}
 \zeta(s,z)\,\chi((1-t)e^{3s})\,H_p(\tau(s),1/z),&z>0,\\
 0,&z\le0 .
 \end{cases}
$$
At each fixed $t<1$ the profile vanishes for
$s\ge\tfrac13\log(1/(1-t))$, uniformly in $z$. For $s\ge2$, its
support in $z$ lies in $(0,1]$. On any bounded interval of $s$,
the support stays away from $z=0$, so the extension by zero is smooth.

Fix $b\ge1$ and $L\ge\ell$. For $x\ge b$ and fixed $t$ and $z>0$,
the support in $[x,x+L]$ lies in $|s-1/z|\le b^{-p}$ since
$\tau(s)=s$ there. Hence for every $z\in\R$,
$$
 \int_x^{x+L}\widehat H_p(t,s,z)^2\dd s\le 2A^2b^{-p}.
$$

For the lower bound, fix any $0<t_0<1$. Choose $x=b$, $z=1/b$
and $t\in(t_0,1)$ so close to $1$ that $(1-t)e^{3(b+L)}\le\sigma$.
Both cutoffs then equal one throughout $[b,b+L]$, and
$$
 \widehat H_p(t,s,1/b)=H_p(s,b)
 =A\psi\bigl(s^p(s-b)\bigr).
$$
As in the proof of \eqref{lower}, this is at least $A/2$ on
$[b,b+\delta b^{-p}]$. Thus, we conclude that
$$
 \frac{\delta}{4}A^2b^{-p}
 \le\sup_{\substack{t_0\le t<1,\,z\in\R\\x\ge b}}
 \int_x^{x+L}\widehat H_p(t,s,z)^2\dd s
 \le 2A^2b^{-p},
$$
uniformly in $t_0\in(0,1)$, $b\ge1$ and $L\ge\ell$.

For each $s>0$, take $z=1/\tau(s)\in(0,2]$ and choose
$t\in(t_0,1)$ with $(1-t)e^{3s}\le\sigma$. Then
$\widehat H_p(t,s,z)=A\psi(0)=A$. Since $0\le\widehat H_p\le A$,
$$
 \sup_{t_0\le t<1,\,z\in\R}\widehat H_p(t,s,z)=A
 \qquad\text{for every }s>0.
$$
Therefore, both the two-sided integral estimates and the radial
envelope of the original profile are preserved. In particular,
for $p=2$ and $A$ chosen as in Example~\ref{ex:llz}, the modified
profile $\widehat H_2$ satisfies \eqref{eq:main} for all
sufficiently large $S$ and violates the circulation bounds of
Li--Liu--Zhang, Palasek, Shahmurov and Chang simultaneously,
even when the time suprema are restricted to an arbitrarily
short interval $[t_0,1)$.

To verify the energy bounds, write $F=\widehat H_p$ and define the
pure swirl field $v(t,r,\theta,z)=r^{-1}F(t,\log(1/r),z)e_\theta$ for $r>0$,
with $v=0$ on the axis. Since $\partial_r s=-1/r$, the change of
variables $r=e^{-s}$ and the angular derivative of $e_\theta$ give
$$
 \begin{aligned}
 \|v(t)\|_2^2
 &=2\pi\iint_{\R^2}|F|^2\dd s\dd z,\\
 \|\grad v(t)\|_2^2
 &=2\pi\iint_{\R^2}
 \left[e^{2s}\left(|F+\partial_sF|^2+|F|^2\right)
                  +|\partial_zF|^2\right]\dd s\dd z .
 \end{aligned}
$$
The contribution from $s\le2$ is uniformly bounded in time by the
spatial cutoffs and smoothness. For $s\ge2$ the support satisfies
$$
 \frac{1}{s+s^{-p}}\le z\le\frac{1}{s-s^{-p}},
 \qquad 0<1-t\le e^{-3s}.
$$
The length of this $z$-interval is $2s^{-p}/(s^2-s^{-2p})\le C s^{-p-2}$.
Thus $\sup_{0<t<1}\|v(t)\|_2^2<\infty$ since $|F|\le A$.
On the same support, $\tau(s)=s$, $\zeta(s,z)=1$ and $(1-t)e^{3s}\le1$.
Since $|s-1/z|\le s^{-p}$ and $z^{-1}\le2s$, the chain rule gives
$$
 \begin{aligned}
 |\partial_sF|
 &\le C_{\psi,\chi}A\bigl(3(1-t)e^{3s}+s^p+ps^{p-1}|s-1/z|\bigr)
 \le C_p A(1+s^p),\\
 |\partial_zF|
 &\le C_{\psi,\chi}A s^p z^{-2}\le C_p A s^{p+2},
 \end{aligned}
$$
where $C_p$ may also depend on $\psi$, $\tau$ and the cutoffs.
Combining the above estimates with $|F|\le A$, we obtain
$$
 \begin{aligned}
 |F+\partial_sF|^2+|F|^2
 \le 3|F|^2+2|\partial_sF|^2
 \le C_p A^2(1+s^{2p}),\quad |\partial_zF|^2&\le C_p A^2s^{2p+4}.
 \end{aligned}
$$
For each $s\ge2$, the support in $(t,z)$ is contained in a
rectangle of measure
$$
 e^{-3s}\left(\frac{1}{s-s^{-p}}-\frac{1}{s+s^{-p}}\right)
 \le Ce^{-3s}s^{-p-2}.
$$
Integrating first in $t$ and $z$ and taking into account the
bounded contribution from $s\le2$, we conclude that
$$
 \begin{aligned}
 \int_0^1\|\grad v(t)\|_2^2\dd t
 &\le C_p A^2\left(1+\int_2^\infty e^{-3s}s^{-p-2}
       \bigl[e^{2s}(1+s^{2p})+s^{2p+4}\bigr]\dd s\right)\\
 &= C_p A^2\left(1+\int_2^\infty
       \bigl[e^{-s}(s^{-p-2}+s^{p-2})+e^{-3s}s^{p+2}\bigr]\dd s\right)
 <\infty .
 \end{aligned}
$$
We use these profiles solely to compare the functional hypotheses.
We do not claim that they arise from Navier--Stokes solutions.

\subsection{Choosing the base radius and the width separately}\label{sec:scope}
The scaling described after Remark~\ref{rmk:width} translates the
logarithmic radial variable and rescales $M_1$. We now compare
\eqref{eq:finite} and \eqref{eq:main} with the radial coordinate
and the data parameters held fixed. Consider the profile
$$
 G(t,s,z)=f(s)=\frac{b}{1+s},\qquad s>0,\quad b>0.
$$
For this profile, we have
$$
 S^{3/2}\mathcal Q(a,S)=q_{a,S}(f)
 \qquad\text{for all }a,S>0.
$$
Since $f$ is decreasing, the supremum in \eqref{mf} is attained
at $x=a$, giving
\begin{equation}\label{eq:separate}
 q_{a,S}(f)=\frac{b^2 S^{5/2}}{(1+a)(1+a+S)},\qquad
 q_S(f)=\frac{b^2 S^{5/2}}{(1+S)(1+2S)} .
\end{equation}
The latter is strictly increasing, since its logarithmic derivative is
$$
 \frac{5}{2S}-\frac{1}{1+S}-\frac{2}{1+2S}>\frac{1}{2S}.
$$
For any prescribed $S\ge S_*(u_0)$, a sufficiently small $b>0$
gives $q_S(f)\le\eta_*$, although $q_T(f)\sim b^2\sqrt{T}/2$
as $T\to\infty$. Thus a bound at one width can hold even when
the normalized integrals diverge at large widths.

Fix $M_0=M_1=1$, so $S_*(u_0)=S_0$. For $S=S_0$ and
$a=3S_0/2$, \eqref{eq:M1} gives $X(a)=e^{3S_0/4}$. Choose $b$ so that
$$
 (1+S_0)(1+2S_0)
 <\frac{b^2 S_0^{5/2}}{\eta_*}
 \le (1+3S_0/2)(1+5S_0/2).
$$
By \eqref{eq:separate}, we have $q_{a,S_0}(f)\le\eta_*<q_{S_0}(f)$.
Thus \eqref{eq:finite} holds at this pair, but monotonicity of
$q_S(f)$ rules out \eqref{eq:main} at every $S\ge S_0$.

\noindent\textbf{The reverse comparison with Li, Liu and Zhang.}
Keep $M_0=M_1=1$ and increase $b$. For $a>0$ and $S\ge S_0$,
the data constraint $X(a)\le e^{3S/4}$ in \eqref{eq:finite}
is equivalent to $a\le3S/2$.
For every pair $(a,S)$ satisfying this constraint,
\eqref{eq:separate} gives
$$
 q_{a,S}(f)\ge \frac{4}{35}b^2\sqrt S
              \ge \frac{4}{35}b^2\sqrt{S_0}.
$$
Consequently, if $b^2>35\eta_*/(4\sqrt{S_0})$,
no pair $(a,S)$ with $a>0$ and $S\ge S_0$ satisfies
both inequalities in \eqref{eq:finite}.
However, since $f(s)\le b s^{-1}$,
the profile $f$ satisfies the pointwise condition of Li, Liu and Zhang
\cite[Theorem~1.1]{LiLiuZhang2026} with $k=1$.
Together with Example~\ref{ex:llz}, this shows that, for bounded
measurable profiles with fixed comparison parameters, neither the
two-parameter condition \eqref{eq:finite} nor the pointwise condition
of Li, Liu and Zhang implies the other. These examples do not
establish such a separation for circulations arising from
Navier--Stokes solutions.

\section*{Declaration on the use of AI}

The author used an AI tool to assist with the calculations for the
examples in Section~\ref{sec:examples} and to edit and proofread the
manuscript. The author independently
verified the tool's suggestions and computations, checked the
references it recommended, and made corrections where necessary.
The author takes full responsibility for the manuscript.

\section*{Acknowledgments}

The author gratefully acknowledges financial support from the China Scholarship Council (CSC).

\section*{Declarations}

\noindent\textbf{Conflict of interest}: The author declares that there is no
conflict of interest.

\noindent\textbf{Availability of data and materials}: Data sharing is
not applicable to this article, as no datasets were generated or
analyzed during the current study.

\bibliographystyle{plain}


\end{document}